\documentclass[12pt,reqno]{amsart}
\usepackage[margin=0.95in]{geometry}
\usepackage{amssymb,hyperref}
\hypersetup{hidelinks}
\newtheorem{theorem}{Theorem}[section]
\newtheorem{lemma}[theorem]{Lemma}
\numberwithin{equation}{section}
\DeclareMathOperator{\cs}{cs}
\DeclareMathOperator{\Syl}{Syl}
\title{Thompson's conjecture for alternating groups}
\author[J. B. Li]{Jinbao Li}
\address{School of Mathematics and Physics, Suqian University, Suqian, Jiangsu 223800, China}
\email{leejinbao25@hotmail.com}

\author[W. J. Shi]{Wujie Shi}
\address{School of Mathematical Sciences, Suzhou University, Suzhou, Jiangsu 215006, China, and School of Mathematics and Artificial Intelligence, Chongqing University of Arts and Sciences, Chongqing 402160, China}
\email{shiwujie@outlook.com}

\author[Y. Yang]{Yong Yang}
\address{Department of Mathematics, Texas State University, 601 University Drive, San Marcos, TX 78666, USA}
\email{yang@txstate.edu}
\hypersetup{pdfauthor={Jinbao Li, Wujie Shi, Yong Yang},pdftitle={Thompson's conjecture for alternating groups}}
\date{December 19, 2026}
\begin{document}
\begin{abstract}
Let $A_n$ be the alternating group of degree $n\ge5$.
We prove that a finite group with trivial center and the same set of
conjugacy class sizes as $A_n$ is isomorphic to $A_n$.
Together with the known results for the other finite nonabelian
simple groups, this completes the proof of Thompson's conjecture
on conjugacy class sizes.
\end{abstract}
\maketitle
\section{Introduction}
All groups considered are finite groups. For a group $G$, write $\cs(G)=\{|x^G|:x\in G\}$.
We use $x^g=g^{-1}xg$ and let $v_r(d)$ denote the exponent of
a prime $r$ in a positive integer $d$. Let $A_n$ and $S_n$ denote the alternating
and symmetric groups of degree $n$, respectively.
The sizes of the conjugacy classes, with their multiplicities,
determine $|G|$. The set $\cs(G)$ alone need not determine $|G|$, since
$\cs(G\times B)=\cs(G)$ for every abelian group $B$.

\subsection*{Origin of the conjecture}
In the 1980s the second author conjectured that a finite group with
the same order and the same set of element orders as a nonabelian
simple group $S$ is isomorphic to $S$ \cite[Problem~12.39]{kourovka}.
This conjecture is now a theorem; see \cite{spectrum} and the
references therein. In a letter to the second author dated
January 4, 1988 \cite{thompson88}, J.~G.~Thompson acknowledged the
second author's progress on alternating groups and discussed his
prospective work on the groups $L_n(q)$. Thompson expressed the hope that the second author
would prove the conjecture, adding that this
``would certainly be a nice theorem''. Motivated by the second
author's work, Thompson then raised a related question concerning
conjugacy class sizes:
``There is a related, but possibly more difficult, problem which
has arisen in connection with Dirichlet series.''
Writing $N(G)$ for $\cs(G)$, he stated the conjecture as follows:
``If $G$, $H$ are finite groups, and $N(G)=N(H)$, and if in
addition, $G$ is a non Abelian simple group while the center of $H$
is $1$, then $G$ and $H$ are isomorphic.'' He added:
``I do not have much evidence for the truth of the conjecture.
However, I think one should be able to prove that if $G$ is a non
Abelian simple group, then $|G|=\mathrm{l.c.m.}_C\,|C|$, where
$C$ ranges over all the conjugacy classes of $G$. If one could
prove this, then in trying to prove the conjecture, one would at
least know that $|G|$ divides $|H|$, which would be a beginning.''
The least common multiple identity was suggested as a first step
toward the conjecture; our proof does not use it.
A.~S.~Kondrat'ev included the conjecture as Problem~12.38 in the
12th edition of the Kourovka Notebook (1992)
\cite[Problem~12.38]{kourovka}.

\subsection*{Progress on the conjecture}
Early results depended on the prime graph of a group $G$: its vertices
are the prime divisors of $|G|$, and distinct primes $r$ and $s$
are adjacent if $G$ has an element of order $rs$. Assume that $G$ is a group with $Z(G)=1$ and $S$ is a nonabelian simple group such that $\cs(G)=\cs(S)$. 
Chen showed that $|G|=|S|$ when the prime graph of $S$ is disconnected in \cite{chen92} and \cite{chen96}. Following his work on sporadic simple groups
\cite{chen92}, he established the conjecture for simple groups
with disconnected prime graph using their order components
\cite{chen96,chen99}.

The first cases with connected prime graph, $A_{10}$ and
$\mathrm{PSL}_4(4)$, were settled by Vasil'ev in 2009
\cite{vasil09}. The classical groups were studied by Ahanjideh
\cite{ahan11,ahan16} and Gorshkov \cite{gorsh12}, and the
exceptional groups of Lie type by Xu and the second author
\cite{xushi} and by Gorshkov, Kaygorodov, Kukharev and Shlepkin
\cite{exceptional}. In 2019 Gorshkov \cite{simple} settled the
remaining cases of types $D_4$ and $D_8$, completing the proof
for the nonabelian simple groups other than alternating groups.

\subsection*{Alternating groups}
Several earlier proofs for $A_n$ use the centralizers of long
cycles. In 2005 Alavi and Daneshkhah \cite[Theorem~1]{alavi}
established the conjecture when one of $n,n-1,n-2$ is a prime
$p\ge5$. A $p$-cycle then fixes at most two points and has
centralizer of order $p$ in $A_n$. With more fixed points, the
centralizer also contains the alternating group on those points.
The remaining cases of degree at most $26$, namely $A_{10}$,
$A_{16}$, $A_{22}$ and $A_{26}$, were established in
\cite{vasil09,gorsh12,xu22,liu14}, respectively.

In 2017 Gorshkov \cite[Corollary, p.~720]{large} proved the conjecture for
$n>1361$ when $n$ or $n-1$ is a sum of two primes. For distinct
odd primes $u,v$ with $n=u+v$ or $n=u+v+1$, the product of disjoint
cycles of lengths $u,v$ has centralizer of order $uv$ in $A_n$.
Such a decomposition into distinct odd primes yields the class size
$n!/(2uv)$ even when a single prime cycle cannot move almost all the
points.

In 2019 Gorshkov \cite[p.~30]{comp} established a
composition factor theorem without any hypothesis on sums of primes.
If $n\ge23$, $Z(G)=1$ and $\cs(G)=\cs(A_n)$, then $G$ has a
composition factor $A_m$ with $p\le m\le n$, where $p$ is the largest
prime at most $n$. Together with earlier work this proves the
conjecture for $n\ge27$ for which $n$ or $n-1$ is a sum of two
primes \cite[Corollary, p.~31]{comp}. The binary Goldbach conjecture
would ensure that this condition holds for every $n\ge27$.
Its verification for even integers up to $4\cdot10^{18}$
\cite{goldbach}, together with the results for smaller degrees,
therefore establishes Thompson's conjecture for
$5\le n\le4\cdot10^{18}$.
Although the Kourovka Notebook lists Problem~12.38 as solved,
citing \cite{simple}, the general alternating-group case in the earlier work depended on
the two-prime hypothesis; see also \cite[Introduction]{order}.
The present paper settles this remaining case without such a hypothesis.

In 2026 Gorshkov and Vasil'ev \cite[Theorem~1.1]{order} proved that
$\cs(G)=\cs(A_n)$ and $|G|=|A_n|$ imply $G\cong A_n$, without
assuming that $Z(G)=1$. Thus every finite nonabelian simple group
is determined by its order and its set of conjugacy class sizes
\cite{order}; see also the survey \cite{arithmetic}.
Their proof for alternating groups uses the equality of group orders
to bound the orders of the Sylow subgroups of the kernel of an almost
simple quotient. The original conjecture still required an unconditional
argument valid for arbitrary alternating groups.
We establish the conjecture for all $A_n$ with $n\ge5$.

\begin{theorem}\label{main}
Let $n\ge5$ and let $G$ be a group with $Z(G)=1$.
If $\cs(G)=\cs(A_n)$, then $G\cong A_n$.
\end{theorem}

\begin{theorem}[Thompson's conjecture]
Let $S$ be a nonabelian simple group and let $G$ be a group with trivial center. If $\cs(G)=\cs(S)$, then $G\cong S$.
\end{theorem}
This follows from Theorem~\ref{main}, \cite{simple} and
the references therein.

Our strategy for proving Theorem \ref{main} is as follows. 
For $n\ge23$, let $p$ be the largest prime at most $n$.
We obtain an almost simple quotient $A_m\le G/K\le S_m$ with
$p\le m\le n$ and show that $K$ has a normal $p$-complement $T$.
We lift a $p$-cycle to an element $x\in G$ of order $p$ with
$x^b=x^a$ for some $b\in G$, where $a$ has order $(p-1)/2$ modulo $p$.
This conjugacy relation and coprime action give a lower bound for
the exponent of each prime dividing $|T:C_T(x)|$. The class size
of $x$ gives an incompatible upper bound, so $x$ centralizes $T$.
We deduce that $x$ centralizes $K$ and has the same class size
as its image in $G/K$. This forces $m=n$, and the
centralizer orders in $A_n$ then give $K=1$.

\section{Class sizes and coprime action}

Suppose that $G$ is a group and $p$ is a prime.
For $N\lhd G$ and $y\in G$, write $\bar y=yN$. We have
\begin{equation}\label{div}
 |N:C_N(y)|\,|\bar y^{G/N}|\ \mid\ |y^G|.
\end{equation}
Indeed,
\[
 |y^G|=|N:C_N(y)|\,|G:NC_G(y)|.
\]
The image of $C_G(y)$ in $G/N$ lies in $C_{G/N}(\bar y)$,
so $|\bar y^{G/N}|$ divides $|G:NC_G(y)|$.

We first give a criterion for the existence of a normal $p$-complement.

\begin{lemma}\label{coset}
Let $N\lhd G$. Suppose $p^2$ divides no class size of $G$ and $p$ divides a class
size of $G/N$. Then $N$ has a normal $p$-complement.
\end{lemma}
\begin{proof}
Fix $P\in\Syl_p(N)$. By Burnside's normal $p$-complement theorem
\cite[7.2.1]{ks}, it suffices to show that $N_N(P)=C_N(P)$.
Let $gN\in G/N$ with $p\mid|\bar g^{G/N}|$.
By \eqref{div}, $p$ does not divide $|N:C_N(y)|$ for any $y\in gN$.
Thus each such $y$ centralizes a Sylow $p$-subgroup of $N$.
The intersections $gN\cap C_G(P^u)$
for $u\in N$ cover $gN$. Each nonempty intersection is a coset
of $C_N(P^u)$ and so has size $|C_N(P)|$. There are
$|N:N_N(P)|$ distinct conjugates of $P$ in $N$. Hence
\[
 |N|\le |N:N_N(P)|\,|C_N(P)|\le |N|.
\]
Therefore $N_N(P)=C_N(P)$, as desired. The normal $p$-complement
$O_{p'}(N)$ is characteristic in $N$.
\end{proof}

\begin{lemma}\label{rank}
Let $N\lhd G$ be a $p'$-group and let $x\in G$ have order $p$.
Suppose $x^b=x^a$ for some $b\in G$ and some integer $a$ of
multiplicative order $e$ modulo $p$. If $r$ is a prime divisor of
$|N:C_N(x)|$, then $r^e\mid |N:C_N(x)|$.
\end{lemma}
\begin{proof}
Let $D=|N:C_N(x)|$ and choose $R_0\in\Syl_r(C_N(x))$.
Let $R$ be an $x$-invariant $r$-subgroup of $N$ maximal subject
to containing $R_0$. If $R\notin\Syl_r(N)$, the normalizer
condition for $r$-groups gives $r\mid |N_N(R):R|$.
Since $R\lhd N_N(R)$, its Sylow $r$-subgroups properly contain $R$.
Their number divides $|N_N(R)|$ and hence is prime to $p$,
so $x$ normalizes one of them,
contrary to maximality.
Thus $R\in\Syl_r(N)$ and $C_R(x)=R_0$, so
$r^{v_r(D)}=|R:C_R(x)|$.

We first show that $b$ can be chosen to normalize $R$ without
changing its action on $x$. Choose $u\in N$ such that $R^{bu}=R$.
Since $x^{bu}=(x^u)^a$ normalizes $R$ and $p\nmid a$, so does $x^u$.
Let $L=N\langle x\rangle$. As
\[
 N_L(R)=N_N(R)\langle x\rangle,
\]
the Sylow $p$-subgroups $\langle x\rangle$ and $\langle x^u\rangle$
of $N_L(R)$ are conjugate by some $v\in N_N(R)$.
Thus $x^{uv}\in\langle x\rangle$. Since $uv\in N$, we have
$x^{uv}N=xN$. As $N\cap\langle x\rangle=1$, it follows that
$x^{uv}=x$. Replacing $b$ by $buv$, we may therefore assume that
$R^b=R$ and $x^b=x^a$.

Consider the Frattini quotient $V=R/\Phi(R)$ over $\mathbb F_r$.
Since $r\mid D$, we have $C_R(x)<R$. If $x$ acted trivially on $V$,
every coset of $\Phi(R)$ would be $x$-invariant and, having size
prime to $p$, would contain an element centralized by $x$.
Thus $R=C_R(x)\Phi(R)=C_R(x)$ by the Frattini property, a contradiction.

Since $b$ normalizes $\langle x\rangle$, the space $C_V(x)$ is
$b$-invariant and $U=V/C_V(x)$ is a nonzero $\langle x,b\rangle$-module.
As the image of $C_R(x)$ in $V$ lies in $C_V(x)$,
\[
 r^{v_r(D)}=|R:C_R(x)|\ge |V:C_V(x)|=r^{\dim_{\mathbb F_r} U}.
\]
By Maschke's theorem, $U$ has no trivial $\langle x\rangle$-constituent.
Let $F$ be a splitting field for $\langle x\rangle$ over $\mathbb F_r$
and $W=F\otimes_{\mathbb F_r}U$. Choose a linear character
$\lambda\colon\langle x\rangle\to F^\times$ occurring in $W$.
Since $\lambda$ is nontrivial, it is faithful, so $x^b=x^a$
implies that its orbit under $\langle b\rangle$ has length $e$.
Each character in this orbit occurs in $W$, a
$\langle x,b\rangle$-module. Hence $\dim_{\mathbb F_r}U=\dim_F W\ge e$
and $r^e\mid D$.
\end{proof}

We also use the following result.

\begin{lemma}[{\cite[Lemma~4]{vasil09}}]\label{p2not}
Let $G$ be a group with trivial center and let $p$ be a prime divisor
of $|G|$. If $p^2$ divides no conjugacy class size of $G$, then a
Sylow $p$-subgroup of $G$ is elementary abelian.
\end{lemma}

\section{Proof of Theorem~\ref{main}}
Let $G$ satisfy the hypotheses of Theorem~\ref{main}.
For $5\le n\le22$, the result follows from \cite[Theorem~1]{alavi}
unless $n\in\{10,16,22\}$. These three cases are established in
\cite{vasil09,gorsh12,xu22}, respectively.
We may therefore assume that $n\ge23$. Let $p$ be the largest prime
at most $n$. By Nagura's theorem \cite[pp.~177--181]{nagura},
the interval $(t,6t/5)$ contains a prime for $t\ge25$.
Taking $t=4k/5$ shows that $(4k/5,k]$ contains a prime for every
integer $k\ge32$. The primes $11,13,17,19,23,29,31$ cover the remaining
integers $11\le k\le31$.
In particular, $p>4n/5$ and $p-1\ge22$. Since $4(p-1)/5>n/2$,
applying the same observation to $p-1$ gives a prime $q$ with $n/2<q<p$.
Every class size of $G$ divides $|A_n|=n!/2$, which is not
divisible by $p^2$ since $p>n/2$. The following proof is divided into five steps.

\textbf{Step 1. Reduction to an almost simple quotient.}

By the main theorem of \cite[p.~30]{comp}, $G$ has a composition factor
$A_m$ with $p\le m\le n$. We show that $A_m$ is itself a chief factor
of $G$. Choose a chief factor $N/M$ that is a direct product of
$\ell$ copies of $A_m$. A $q$-cycle in $A_m$ has
class size divisible by $p$, since its centralizer in $S_m$ has
order $q(m-q)!$ with $m-q<p$.
If $\ell\ge2$, an element with a $q$-cycle in each of two direct
factors and the identity in the others has class size in $N/M$
divisible by $p^2$. For $y\in N$, the class size of $yM$ in
$N/M$ divides $|y^N|$ by \eqref{div}, and $|y^N|$ divides
$|y^G|$ since $N\lhd G$. Thus $\ell=1$.
Let $K$ be the kernel of the conjugation action of $G$ on
$N/M\cong A_m$. Since conjugation by $N$ induces all inner
automorphisms of $N/M$ and $m\ge23$, we may identify
$H=G/K$ with a subgroup of $S_m=\operatorname{Aut}(A_m)$
containing $A_m$.

Since $p$ divides the class size of a $q$-cycle in $H$,
Lemma~\ref{coset} gives a normal $p$-complement $T$ of $K$.
Since $T$ is characteristic in $K$, we have $T\lhd G$.

\textbf{Step 2. Lifting a \texorpdfstring{$p$}{p}-cycle to an element of order \texorpdfstring{$p$}{p}.}

Let $c$ be a $p$-cycle in $H$. To apply Lemma~\ref{rank}, we seek
an element $x$ of order $p$ mapping to $c$ and satisfying $x^b=x^a$
for some $b\in G$, where $a$ has multiplicative order $(p-1)/2$
modulo $p$.

Choose $P\in\Syl_p(G)$ with $PK/K=\langle c\rangle$ and let
$P_0=P\cap K$. Then $P_0\in\Syl_p(K)$ and $K=TP_0$. Since $p^2$ divides no class size of $G$, Lemma \ref{p2not} implies that $P$ is elementary abelian. Therefore $P\le C_G(P)$ and the group $N_G(P)/C_G(P)$ is a $p'$-group
acting on the $\mathbb F_p$-space $P$.
As $K\lhd G$, the subgroup $P_0$ is invariant under $N_G(P)$.
By Maschke's theorem, it has an $N_G(P)$-invariant complement in $P$.
As $|P:P_0|=p$, we can choose a generator $x$ of this complement
mapping to $c$.

Choose an integer $a$ of multiplicative order $(p-1)/2$ modulo $p$.
Since $a$ is a square modulo $p$, choose $d$ with $d^2\equiv a\pmod p$.
As $c$ and $c^d$ are $p$-cycles, $c^g=c^d$ for some $g\in S_m$.
Then $h=g^2\in A_m$ satisfies $c^h=c^a$.
Since $h$ normalizes $\langle c\rangle$, every preimage of $h$
belongs to $N_G(KP)$. As $P\in\Syl_p(KP)$, the Frattini argument
gives $N_G(KP)=KP N_G(P)=K N_G(P)$.
Hence there is $b\in N_G(P)$ mapping to $h$. Since $b$ normalizes
$\langle x\rangle$, which maps isomorphically onto $\langle c\rangle$,
we have $x^b=x^a$.

\textbf{Step 3. The action of \texorpdfstring{$x$}{x} on \texorpdfstring{$K$}{K}.}

We claim that $x$ centralizes $T$. Write $D=|T:C_T(x)|$.
Suppose that $D>1$ and let $r$ be a prime divisor of $D$.
By Lemma~\ref{rank}, $v_r(D)\ge(p-1)/2$. We shall obtain a
contradictory upper bound from the class size of $x$.

Since $C_T(x)=T\cap C_K(x)$, we have
$D=|TC_K(x):C_K(x)|$, which divides $|K:C_K(x)|$.
Applying \eqref{div} to $K\lhd G$ gives
\[
 D\,|c^H|\mid |x^G|\mid n!/2.
\]
Thus $D|H|\mid(n!/2)|C_H(c)|$. As $m!/2\mid|H|$ and
$|C_H(c)|\mid|C_{S_m}(c)|=p(m-p)!$, we have
$D\mid(n!/m!)p(m-p)!$. Since $p\nmid D$, we obtain
\[
 D\mid \frac{n!}{m!}(m-p)!=\binom{n}{m}(n-m)!(m-p)!
 \mid \binom{n}{m}(n-p)!.
\]
By Legendre's formula,
\[
 v_r\binom{n}{m}=\sum_{j\ge1}\left(
 \left\lfloor\frac{n}{r^j}\right\rfloor
 -\left\lfloor\frac{m}{r^j}\right\rfloor
 -\left\lfloor\frac{n-m}{r^j}\right\rfloor\right).
\]
Each summand is either $0$ or $1$, since
$\lfloor a+b\rfloor-\lfloor a\rfloor-\lfloor b\rfloor\in\{0,1\}$
for all real numbers $a,b$, and is zero if $r^j>n$.
Thus $v_r\binom{n}{m}\le\lfloor\log_r n\rfloor$.
Also, by Legendre's formula,
\[
 v_r((n-p)!)=\sum_{j\ge1}\left\lfloor\frac{n-p}{r^j}\right\rfloor
 \le\sum_{j\ge1}\frac{n-p}{r^j}=\frac{n-p}{r-1}.
\]
Consequently,
\[
 v_r(D)\le \lfloor\log_r n\rfloor+\frac{n-p}{r-1}
 \le \log_2 n+n-p.
\]
Since $n<5p/4$, we have
\[
 \log_2 n+n-p<\log_2(5p/4)+p/4<(p-1)/2.
\]
Indeed, the function $f(t)=t/4-\log_2(5t/4)$ satisfies
$f'(t)=1/4-1/(t\log 2)>0$ for $t\ge23$, and
$f(23)>23/4-5=3/4>1/2$.
This contradicts the lower bound from Lemma~\ref{rank}. Hence $x$ centralizes $T$.
Since $P$ is abelian and $K=TP_0$, we have $K\le C_G(x)$.

Let $J$ be the inverse image of $C_H(c)$ in $G$. Clearly
$C_G(x)\le J$. Since $KP\lhd J$ and $P\in\Syl_p(KP)$,
the Frattini argument gives $J=K(N_G(P)\cap J)$. Every element of $N_G(P)\cap J$ normalizes
$\langle x\rangle$ and fixes $c$, so it centralizes $x$.
Since $K\le C_G(x)$, we have $J=C_G(x)$ and thus $|x^G|=|c^H|$.

\textbf{Step 4. Identifying the alternating composition factor as \texorpdfstring{$A_n$}{An}.}

Since $|c^H|=|x^G|$ and $\cs(G)=\cs(A_n)$, choose $y\in A_n$
with $|y^{A_n}|=|c^H|$.

Since $p$ and $q$ divide $|H|$ only to the first power and
$p\mid |C_H(c)|\mid p(m-p)!$ with $m-p<q$, the class size $|c^H|$
is prime to $p$ and divisible by $q$. As $|A_n|$ is not divisible
by $q^2$, we have $p\mid |C_{A_n}(y)|$ and $q\nmid |C_{A_n}(y)|$.
By Cauchy's theorem and $p>n/2$, $C_{A_n}(y)$ contains a $p$-cycle $u$.
On the support of $u$, the permutation $y$ acts as a power of $u$.
If this power is trivial, the alternating group on those $p$ points
lies in $C_{A_n}(y)$, contrary to $q<p$ and $q\nmid|C_{A_n}(y)|$.
Thus $y$ has a unique $p$-cycle (as $p>n/2$), whose support
is preserved by its centralizer. Hence \[|C_{A_n}(y)|\le p(n-p)!.\]
If $m<n$, then $p\le m\le n-1$ and
\[
 \frac{n!}{2p(n-p)!}\le |y^{A_n}|=|c^H|
 \le |c^{S_m}|=\frac{m!}{p(m-p)!}
 \le \frac{(n-1)!}{p(n-1-p)!}.
\]
This implies $n\le2(n-p)$, contrary to $p>n/2$.
Hence $m=n$.

\textbf{Step 5. Proving that the kernel is trivial.}

Let $s_1\in A_n$ be an $n$-cycle if $n$ is odd and an
$(n-1)$-cycle if $n$ is even. Then $C_{S_n}(s_1)=\langle s_1\rangle$
has odd order. If $H=S_n$, then $v_2(|s_1^H|)=v_2(|A_n|)+1$.
But by \eqref{div}, $|s_1^H|$ divides the class size of any
preimage of $s_1$ in $G$, and hence divides $|A_n|$.
This contradiction gives $H=A_n$.

Since $K\lhd G$, we have $C_G(K)\lhd G$. Moreover, $x\in C_G(K)$
and its image $c$ in $G/K=A_n$ is nontrivial. The simplicity of
$A_n$ therefore gives $KC_G(K)/K=G/K$, so $G=KC_G(K)$.
It remains to show that $K$ is abelian. Indeed, in that case
$K\le C_G(K)$, so $G=C_G(K)$ and hence $K\le Z(G)=1$.

Let $\rho: G\to A_n$ be the quotient map obtained by identifying
$G/K$ with $A_n$, and let $k\in K$. Since $G=KC_G(K)$, we have
$\rho(C_G(K))=A_n$. For every $s\in A_n$, choose
$z\in C_G(K)$ such that $\rho(z)=s$. As $z$ centralizes $K$, we have
$C_K(zk)=C_K(k)$. Moreover, $\rho(zk)=s$. By \eqref{div},
\[
 |K:C_K(k)|\,|s^{A_n}|\mid |(zk)^G|\mid |A_n|.
\]
Thus $|K:C_K(k)|$ divides $|C_{A_n}(s)|$.

For odd $n$, let $s_2\in A_n$ be an $(n-2)$-cycle; for even $n$,
let $s_2\in A_n$ be the product of disjoint cycles of lengths $n-2$
and $2$. In either case $C_{S_n}(s_2)$ has order $2(n-2)$ and
contains a transposition: the transposition of the two fixed points
when $n$ is odd, and the $2$-cycle of $s_2$ when $n$ is even.
Thus $|C_{A_n}(s_2)|=n-2$.
If $n$ is odd, then $|C_{A_n}(s_1)|=n$ and $\gcd(n,n-2)=1$.
If $n$ is even, then $|C_{A_n}(s_1)|=n-1$ and
$\gcd(n-1,n-2)=1$. Thus the two centralizer orders are coprime. Since $|K:C_K(k)|$ divides $|C_{A_n}(s_1)|$ and $|K:C_K(k)|$ divides $|C_{A_n}(s_2)|$ by the foregoing argument, we conclude that $K=C_K(k)$ for every $k\in K$, and $K$ is abelian.
It follows that $K=1$ and $G\cong A_n$, completing the proof.\hfill$\square$

\section*{Acknowledgments}
Jinbao Li was funded by the Suqian Sci \& Tech Program (Grant No. K202432). Wujie Shi was supported by the NSF of China (Grant Nos. 11171364 and 11271301).
Yong Yang was partially supported by the Simons Foundation
(Award No.~918096).

OpenAI's ChatGPT was used for mathematical exploration and editorial
assistance.
The authors checked the final arguments and are responsible
for the contents of the paper.

\end{document}